\documentclass[11pt]{article}
\usepackage[T1]{fontenc}
\usepackage{lmodern}
\usepackage[a4paper,margin=1in]{geometry}
\usepackage{amsmath,amssymb,amsthm}
\usepackage{microtype}
\usepackage{tikz,needspace}
\usetikzlibrary{arrows.meta}
\usepackage[hidelinks]{hyperref}

\DeclareMathOperator{\ex}{ex}
\newtheorem{theorem}{Theorem}[section]
\newtheorem{lemma}[theorem]{Lemma}
\newtheorem{conjecture}{Conjecture}
\hypersetup{
  pdftitle={Tur\'an's conjecture for complete 3-uniform hypergraphs is false},
  pdfauthor={Jie Ma and Ziyuan Zhao},
  pdfsubject={Tur\'an densities of complete 3-uniform hypergraphs}
}

\newcommand{\K}[1]{K_{#1}^3}
\newcommand{\eps}{\varepsilon}
\definecolor{ink}{RGB}{23,60,80}
\definecolor{pairred}{RGB}{172,47,34}
\definecolor{pairblue}{RGB}{15,83,155}
\colorlet{cellR}{pairred!83!white}
\colorlet{cellB}{pairblue!22!white}
\colorlet{cellW}{white}
\colorlet{cellF}{white}
\newcommand{\overviewrow}[2]{%
  \foreach \tone [count=\colindex from 0] in {#2}{%
    \fill[cell\tone] ({\colindex},{#1})
      rectangle ({\colindex+1},{#1+1});
  }%
}
\newcommand{\pairrow}[2]{%
  \foreach \tone [count=\colindex from 0] in {#2}{%
    \fill[cell\tone] (\colindex,#1) rectangle ++(1,1);
  }%
}
\newcommand{\squarelabels}[1]{%
 \foreach \tagname [count=\j from 0] in {#1}{%
  \node[anchor=south,inner sep=2.7pt] at (\j+0.5,0) {$\tagname$};
  \node[anchor=east,inner sep=3.2pt] at (0,\j+0.5) {$\tagname$};
 }%
}
\newcommand{\pairgrid}[2]{%
 \foreach \k in {1,...,#1}{
   \draw[white,line width=.6pt] (\k,0)--(\k,#1) (0,\k)--(#1,\k);
 }
 \foreach \k in {#2}{
   \draw[ink,line width=.54pt] (\k,0)--(\k,#1) (0,\k)--(#1,\k);
 }
 \draw[ink,line width=.65pt] (0,0) rectangle (#1,#1);
}

\begin{document}

\begingroup
\renewcommand{\thefootnote}{\fnsymbol{footnote}}
\begin{center}
  {\Large\bfseries Tur\'an's conjecture for complete $3$-uniform hypergraphs is false\par}
  \vspace{1.2em}
  {\large Jie Ma\footnote{%
    School of Mathematical Sciences, University of Science and Technology of China,
    Hefei, Anhui 230026, China, and
    Yau Mathematical Sciences Center, Tsinghua University, Beijing 100084, China.
    \href{mailto:jiema@ustc.edu.cn}{\texttt{jiema@ustc.edu.cn}}.}
   \quad and \quad Ziyuan Zhao\footnote{%
    School of Mathematical Sciences, University of Science and Technology of China,
    Hefei, Anhui 230026, China.
    \href{mailto:zyzhao2024@mail.ustc.edu.cn}{\texttt{zyzhao2024@mail.ustc.edu.cn}}.}\par}
\end{center}
\endgroup
\setcounter{footnote}{0}
\vspace{0.5em}

\begin{abstract}
We prove that $\pi(K_k^3)>1-4/(k-1)^2$ for every $k\ge 5$, disproving Tur\'an's conjecture for complete $3$-uniform hypergraphs.
\end{abstract}

\section{Introduction}

An $r$-uniform hypergraph (for short, an $r$-graph) $H$ consists of a vertex set $V(H)$ and an edge set
$E(H)\subseteq\binom{V(H)}{r}$; we write $e(H)=|E(H)|$.
For a fixed $r$-graph $F$, the Tur\'an number $\ex(n,F)$ is the
maximum number of edges in an $n$-vertex $r$-graph containing no
copy of $F$. A standard averaging argument shows that $\ex(n,F)/\binom{n}{r}$ is nonincreasing
in $n$, so the limit
\[
  \pi(F)=\lim_{n\to\infty}\frac{\ex(n,F)}{\binom{n}{r}}
\]
exists and is called the \emph{Tur\'an density} of $F$. 

Let $K_k^r$ denote the complete $r$-graph on $k$ vertices.
Tur\'an's theorem~\cite{Turan1941} determines $\ex(n,K_k^2)$ for every
$k\ge 3$, with the extremal graph being the complete balanced $(k-1)$-partite graph. In particular, this implies that $\pi(K_k^2)=1-1/(k-1)$.
Tur\'an~\cite{Turan1961} asked to determine $\pi(K_k^r)$ for all $k>r\ge3$. 
When $k-1$ is divisible by $r-1$,
Tur\'an~\cite{Turan1970} made an explicit conjecture that
\[
  \pi(K_k^r)=1-\left(\frac{r-1}{k-1}\right)^{r-1}.
\]
Sidorenko~\cite{Sidorenko1981,Sidorenko1995} disproved this conjecture for every uniformity $r\ge4$.
To date, no exact value of $\pi(K_k^r)$ is known for any $k>r\ge3$.
Erd\H{o}s~\cite{Erdos1981} offered \$500 for determining even one such
density. We refer the reader to the surveys of
Sidorenko~\cite{Sidorenko1995} and Keevash~\cite{Keevash2011} for the history
and developments of this problem.

In this paper, we focus on the case $r=3$ and, in particular, on the following classical conjecture of Tur\'an~\cite{Turan1970,Sidorenko1995}.

\begin{conjecture}[Tur\'an]\label{conj:turan}
For every integer $k\ge4$,
\[
  \pi(K_k^3)=1-\frac{4}{(k-1)^2}
  .
\]
\end{conjecture}

Erd\H{o}s repeatedly emphasized Tur\'an's conjectures for complete
hypergraphs in his problem papers, particularly the cases $K_4^3$ and
$K_5^3$; see, for example,~\cite{Erdos1969,Erdos1971,Erdos1974}.
These cases predict $\pi(K_4^3)=5/9$ and $\pi(K_5^3)=3/4$, respectively.
The corresponding lower bounds follow from classical constructions
(see~\cite{Sidorenko1995}), which we briefly recall as follows.

For $K_4^3$, partition the vertices into three parts $V_0,V_1,V_2$ of
asymptotically equal size. Take all triples meeting all three parts, together
with all triples having two vertices in $V_i$ and one in $V_{i+1}$, where
indices are taken modulo~$3$. This hypergraph is $K_4^3$-free and has
asymptotic edge density $5/9$.
For $K_5^3$, partition the vertices into two parts of asymptotically equal
size and take all triples meeting both parts. Every clique has at most two
vertices in each part, so this construction is $K_5^3$-free and has
asymptotic edge density $3/4$.

These examples extend to every $k\ge4$ by a simple combination.
Write $k-1=2a+3b$, where $a$ is a nonnegative integer and $b\in\{0,1\}$.
Partition the vertices into $a$ parts of size $2n/(k-1)+O(1)$ and $b$ parts
of size $3n/(k-1)+O(1)$.
Put no edges inside the first $a$ parts and, if $b=1$, place the preceding
$K_4^3$-free construction inside the remaining part.
Include every triple meeting at least two parts.
Every clique contains at most two vertices from each independent part
and at most three from the remaining part, if present, giving at most
$2a+3b=k-1$ vertices in total.
The construction is therefore $K_k^3$-free, and its asymptotic edge
density is
\[
  1-a\left(\frac{2}{k-1}\right)^3
   -\frac49 b\left(\frac{3}{k-1}\right)^3
  =1-\frac{4}{(k-1)^2}.
\]

In this paper, we disprove Conjecture~\ref{conj:turan} for every $k\ge5$.
Our main result is the following.

\begin{theorem}\label{thm:main}
For every integer $k\ge5$,
\[
  \pi(K_k^3)>1-\frac{4}{(k-1)^2}.
\]
\end{theorem}

This shows that the classical constructions above are not asymptotically optimal for any $k\ge 5$.
In particular, Theorem~\ref{thm:main} gives $\pi(K_5^3)>3/4$.
The case $k=4$, namely $\pi(K_4^3)=5/9$, remains open.

The rest of the paper is organized as follows.
Section~\ref{sec:five} proves the case $k=5$ of Theorem~\ref{thm:main},
and Section~\ref{sec:six} adapts this construction to the case $k=6$.
Section~\ref{sec:more} derives all remaining cases $k\ge7$ from the
construction for $k=5$.

\section{\texorpdfstring{The case $k=5$}{The case k = 5}}\label{sec:five}

In this section, we construct, for every $n\ge5$, a $\K5$-free $3$-graph
on $n$ vertices with at least $(3/4+\delta)\binom n3$ edges, where
$\delta>0$ is an absolute constant. We begin with a proof sketch.

Let $R$ be a graph on a set $V$ of $n$ vertices. Colour every pair red
if it is an edge of $R$ and blue otherwise. A triple is
\emph{nonmonochromatic} if its three pairs are not all the same colour.
Let $F(R)$ be the $3$-graph on $V$ whose edges are the nonmonochromatic
triples. If $R$ is the disjoint union of two cliques, then $F(R)$
consists of all triples meeting both cliques. Thus the classical
construction of density $3/4$ arises by taking two cliques of
asymptotically equal size.

The copies of $\K5$ in $F(R)$ have a simple description. In a red--blue
colouring of the complete graph on five vertices with no monochromatic
triangle, no vertex has three
neighbours of one colour: the pairs among those neighbours would all
have the other colour. Hence every vertex has exactly two neighbours
of each colour, so each colour forms a cycle of length five, denoted
$C_5$. It follows that five vertices span a $\K5$ in $F(R)$ if and
only if they induce a $C_5$ in $R$; see also~\cite{BHS}.

Our improvement comes from adding triples inside a red clique.
Let $X\subseteq V$ span a clique in $R$. Since every triple in $X$
is red, $X$ is independent in $F(R)$. Partition $X$ into three sets
$X_1,X_2,X_3$ and write
$X_1X_2X_3:=\{x_1x_2x_3:x_i\in X_i,\ i=1,2,3\}$
for the edges of the complete tripartite $3$-graph with these parts.
Define a $3$-graph $G$ on $V$ by
\begin{equation}\label{eq:G}
  E(G)=E(F(R))\cup X_1X_2X_3.
\end{equation}
We must choose $R$ so
that it has no induced $C_5$ and no copy of $\K5$ is created by the
added triples.

To explain the density calculation, consider the following random
model. Let $\mathcal P$ be a finite family of vertex classes containing
$X_1,X_2,X_3$, with positive weights $w(U)$ satisfying
$\sum_{U\in\mathcal P}w(U)=1$.
Assign each vertex of $V$ independently to a class according to these
weights. Conditional on the assignments, colour the pairs independently,
with the probability of red depending only on the classes of their
endpoints. Require all pairs within $X=X_1\cup X_2\cup X_3$ to be red.
For fixed distinct vertices $x,y,z$ and a class $U\in\mathcal P$, set
\[
  p(U)=\Pr(xy\in E(R)\mid x\in U).
\]
Thus $p(U)$ is the conditional probability of a red pair when one
endpoint lies in $U$, with probability taken over both the class
assignments and the pair colours.
Using Goodman's counting argument~\cite{Goodman}, we can derive that
\begin{equation}\label{eq:goodman}
  \Pr(xyz\in E(G))=
  \frac34+6w(X_1)w(X_2)w(X_3)
  -3\sum_{U\in\mathcal P}w(U)\left(p(U)-\frac12\right)^2.
\end{equation}
Indeed, conditional on $x\in U$, the colours of $xy$ and $xz$ are
independent and differ with probability $2p(U)(1-p(U))$.
Every nonmonochromatic triple has exactly two vertices incident with
both colours. Counting these vertices gives
$\Pr(xyz\in E(F(R)))=3\sum_{U\in\mathcal P}w(U)p(U)(1-p(U))$.
Completing the square gives the first and last terms
in~\eqref{eq:goodman}. The added triples are disjoint from $E(F(R))$,
and $x,y,z$ can occupy $X_1,X_2,X_3$ in six orders, giving the middle term.

This identity separates the gain from adding triples from the loss
caused by deviations of $p(U)$ from $1/2$.
Our construction has two steps. In Subsection~\ref{subsec:colouring},
we specify colouring rules that make $G$ $\K5$-free for every choice
of the class sizes and of the pair colours left arbitrary.
In Subsection~\ref{subsec:density}, we choose the weights and the
remaining red probabilities using a small parameter $\eps>0$.
We arrange that $w(X_i)=3\eps$ for $i=1,2,3$ and
$p(U)=1/2+O(\eps^2)$ for every $U\in\mathcal P$ as $\eps\to0$.
The gain in~\eqref{eq:goodman} is then $162\eps^3$, whereas the loss
is only $O(\eps^4)$, giving the desired improvement for sufficiently
small $\eps$.

\subsection{The 2-colouring: the definition of \texorpdfstring{$R$}{R}}\label{subsec:colouring}

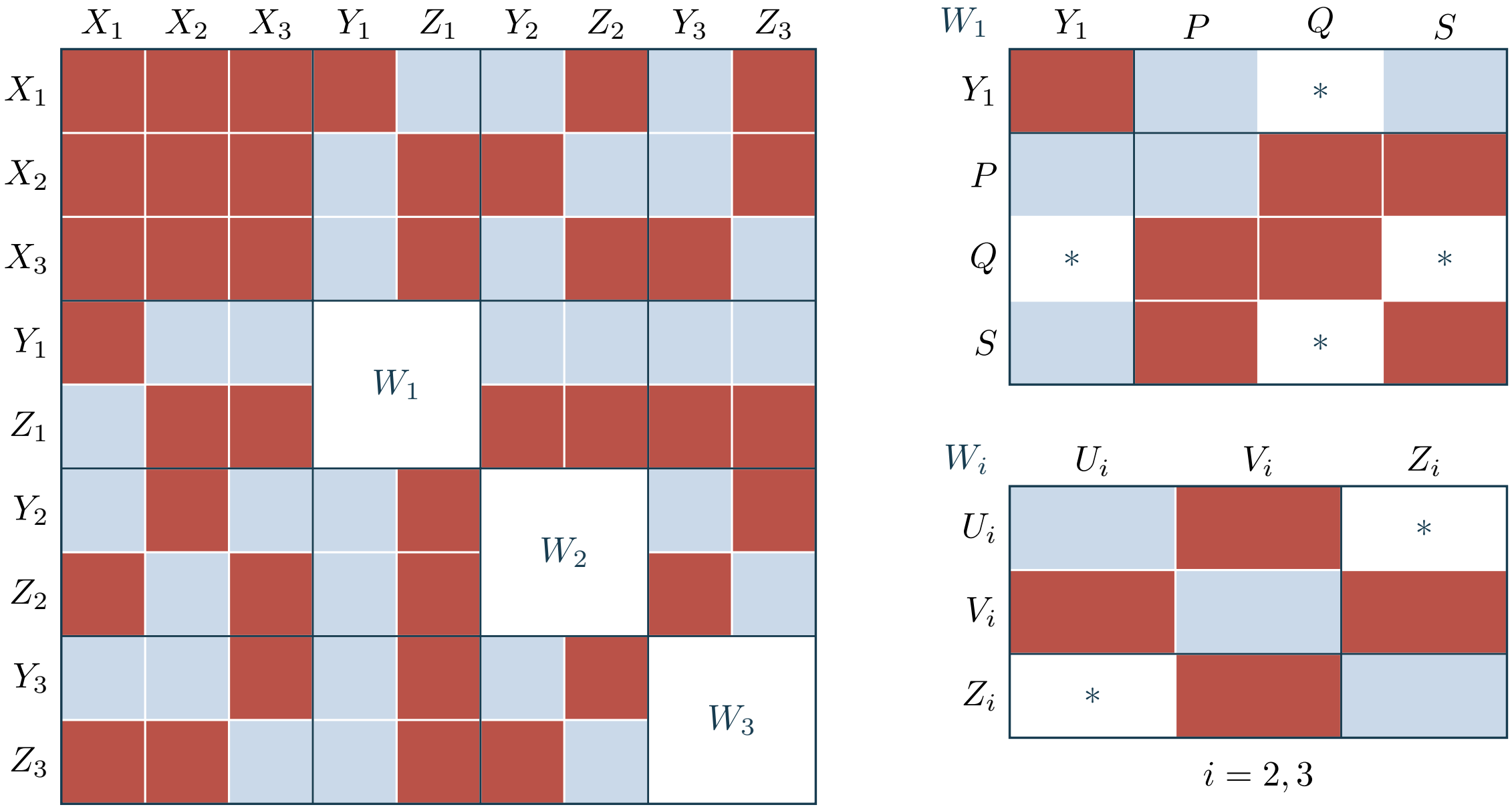
\begin{figure}[!ht]
\centering
\begin{tikzpicture}[x=1pt,y=1pt,font=\small]
  \begin{scope}[x=23.6pt,y=-23.6pt]
    \squarelabels{X_1,X_2,X_3,Y_1,Z_1,Y_2,Z_2,Y_3,Z_3}
    \overviewrow{0}{R,R,R,R,B,B,R,B,R}
    \overviewrow{1}{R,R,R,B,R,R,B,B,R}
    \overviewrow{2}{R,R,R,B,R,B,R,R,B}
    \overviewrow{3}{R,B,B,W,W,B,B,B,B}
    \overviewrow{4}{B,R,R,W,W,R,R,R,R}
    \overviewrow{5}{B,R,B,B,R,W,W,B,R}
    \overviewrow{6}{R,B,R,B,R,W,W,R,B}
    \overviewrow{7}{B,B,R,B,R,B,R,W,W}
    \overviewrow{8}{R,R,B,B,R,R,B,W,W}
    \pairgrid{9}{3,5,7}
    \foreach \i/\a in {1/4,2/6,3/8}{
      \node[ink] at (\a,\a) {$W_{\i}$};
    }
  \end{scope}
  \begin{scope}[shift={(267,0)}]
    \begin{scope}[x=35pt,y=-23.6pt]
      \squarelabels{Y_1,P,Q,S}
      \pairrow{0}{R,B,F,B}
      \pairrow{1}{B,B,R,R}
      \pairrow{2}{F,R,R,F}
      \pairrow{3}{B,R,F,R}
      \pairgrid{4}{1}
      \foreach \x/\y in {0/2,2/0,2/3,3/2}{
        \node[ink] at (\x+.5,\y+.5) {$\ast$};
      }
      \node[ink,anchor=east,inner sep=0pt] at (-.16,-.32) {$W_1$};
    \end{scope}
  \end{scope}
  \begin{scope}[shift={(267,-123)}]
    \begin{scope}[x=46.66667pt,y=-23.6pt]
      \squarelabels{U_i,V_i,Z_i}
      \pairrow{0}{B,R,F}
      \pairrow{1}{R,B,R}
      \pairrow{2}{F,R,B}
      \pairgrid{3}{2}
      \foreach \x/\y in {0/2,2/0}{
        \node[ink] at (\x+.5,\y+.5) {$\ast$};
      }
      \node[ink,anchor=east,inner sep=0pt] at (-.12,-.32) {$W_i$};
      \node[below=3pt] at (1.5,3) {$i=2,3$};
    \end{scope}
  \end{scope}
\end{tikzpicture}
\caption{\small The colouring of the pairs of $V$. The arrays on the right specify the
three white blocks. Red cells indicate red pairs, light cells indicate blue pairs,
and stars indicate arbitrary colours.}
\label{fig:colouring}
\end{figure}

The colouring is illustrated in Figure~\ref{fig:colouring}.
Partition $V$ into sets $X_i,Y_i,Z_i$ for $i\in[3]:=\{1,2,3\}$,
allowing empty classes throughout the construction.
Put $X=X_1\cup X_2\cup X_3$ and $W_i=Y_i\cup Z_i$.
Partition $Z_1$ into $P,Q,S$ and $Y_i$ into $U_i,V_i$ for $i=2,3$,
and let $\mathcal P$ be the resulting family of thirteen classes.
For disjoint sets $A,B$, write $AB=\{ab:a\in A,\ b\in B\}$.
Call the pairs in
\[
  Y_1Q\cup QS\cup U_2Z_2\cup U_3Z_3
\]
\emph{free pairs} and leave their colours unspecified.
Colour all pairs within each of $X,Y_1,Q,S$ red, together with
the pairs in $X_iY_i$ and $(X\setminus X_i)Z_i$ for $i\in[3]$.
Also colour red the pairs in
\[
  Z_1(W_2\cup W_3),\quad Y_2Z_3,\quad Z_2Y_3,\quad
  P(Q\cup S),\quad V_i(U_i\cup Z_i)\quad(i=2,3).
\]
Colour all remaining non-free pairs blue.
After assigning red or blue to each free pair, let $R$ be the
graph on $V$ consisting of the red pairs.

\begin{lemma}\label{lem:construction}
For every red--blue colouring of the free pairs, $R$ contains no
induced $C_5$ and the $3$-graph $G$ defined in~\eqref{eq:G} is
$\K5$-free.
\end{lemma}

For the next two arguments, allow the colours inside each $W_i$ to be arbitrary,
keeping all other colours as specified above.

We first show that no copy of $\K5$ in $G$ contains an added triple.
Suppose otherwise, and let its vertices be $x_1,x_2,x_3,u,v$, where
$x_i\in X_i$. If $u\in X_i$, then $ux_ix_j$ is red for $j\ne i$
and does not belong to $X_1X_2X_3$, so it is not an edge of $G$.
If $u\in Z_i$, then $u$ and the two $x_j$ with $j\ne i$ form a red
triple outside $X_1X_2X_3$, again a contradiction.
The same applies to $v$, so $u,v\in Y_1\cup Y_2\cup Y_3$.
All pairs between distinct $Y_i$'s are blue. Hence, if $uv$ is red,
then $u,v\in Y_i$ for some $i$, and $uvx_i$ is red.
If $uv$ is blue, choose $j\in[3]$ with $u,v\notin Y_j$; then
$uvx_j$ is blue. In either case, this monochromatic triple lies
outside $X_1X_2X_3$ and is therefore missing from $G$.

Consequently, $G$ is $\K5$-free if and only if $R$ has no induced
$C_5$. The following lemma reduces this condition to the three
graphs $R[W_i]$.

\begin{lemma}\label{lem:cycle}
Suppose that the following hold for each $i\in[3]$.
\begin{enumerate}
\renewcommand{\labelenumi}{\textup{(\roman{enumi})}}
\setlength{\itemsep}{2pt}\setlength{\topsep}{4pt}
\item $R[W_i]$ contains no induced $C_5$.
\item If the red edges between distinct vertices $y,y'\in Y_i$ and
distinct vertices $z,z'\in Z_i$ form a perfect matching, then the
pairs $yy'$ and $zz'$ have the same colour.
\end{enumerate}
Then $R$ has no induced $C_5$. If $X_1,X_2,X_3$ are all nonempty,
the converse also holds.
\end{lemma}

\begin{proof}
For the converse, suppose that $R$ has no induced $C_5$ and that
$X_1,X_2,X_3$ are nonempty. Condition (i) is immediate.
A violation of (ii) gives an induced path on four vertices: its
endpoints lie in one of $Y_i,Z_i$ and its internal vertices lie in
the other. Indeed, the two cross-edges form a matching, and exactly
one of $yy',zz'$ is red.
If the endpoints lie in $Y_i$, any vertex of $X_i$ completes this
path to an induced $C_5$. If they lie in $Z_i$, any vertex of $X_j$
with $j\ne i$ does so. Thus (ii) is also necessary.

Now assume (i) and (ii), and suppose that a set $L$ of five vertices
induces a $C_5$ in $R$. Both the red and blue graphs on $L$ are
$5$-cycles. In particular, each vertex has two neighbours of each
colour, and neither colour contains a triangle.
For any two vertices of $L$, exactly two of the other three are
adjacent in $R$ to just one of them. Thus $L$ meets each $X_i$ in
at most one vertex, since two vertices in $X_i$ have identical
neighbours outside that pair.

Suppose that $L$ contains two vertices of $Y_i$ or two of $Z_i$.
Every vertex outside $W_i$ is adjacent to both or neither, so the
two vertices distinguishing this pair must lie in $W_i$.
Hence $|L\cap W_i|\ge4$, and (i) forces equality.
The remaining vertex of $L$ is adjacent to all or none of each
of $Y_i,Z_i$. Its two red neighbours therefore lie in one of these
sets, and its two blue neighbours lie in the other.
Deleting this vertex leaves an induced path whose endpoints lie
in one set and whose internal vertices lie in the other,
contrary to (ii).

It follows that $L$ meets five distinct classes. Denote their
representatives, when present, by $x_i,y_i,z_i$.
If $z_1\in L$, its two blue neighbours must be $x_1,y_1$.
But then $y_1$ has only one possible red neighbour, namely $x_1$,
a contradiction. Hence $z_1\notin L$.
Without $z_1$, the only possible red neighbour of $y_1$ is again
$x_1$, so $y_1\notin L$.
If $x_1\in L$, its two blue neighbours must be $y_2,y_3$,
giving a blue triangle.
Thus $L$ meets five of the six classes $X_i,Y_i,Z_i$ with $i=2,3$.
Of the two disjoint triples of classes $(X_2,Y_2,Z_3)$ and
$(X_3,Y_3,Z_2)$, one is fully represented in $L$.
Its three vertices form a red triangle, a contradiction.
\end{proof}

\begin{proof}[Proof of Lemma~\ref{lem:construction}]
Return to the prescribed colouring and colour the free pairs arbitrarily.
We verify the two conditions of Lemma~\ref{lem:cycle}, beginning with (i).
Suppose an induced $C_5$ in $R[W_1]$ meets $Y_1$.
Since $Y_1$ is a clique, the cycle meets it in one vertex or two
consecutive vertices. The two neighbours of this segment outside
$Y_1$ are nonconsecutive vertices of $Q$, so their red edge is a chord.
The cycle also cannot lie entirely in $Z_1=P\cup Q\cup S$.
Indeed, it cannot meet both $P$ and $Q\cup S$: all pairs between
these two sets are red, which would give some cycle vertex at
least three red neighbours. Nor can it lie within either set,
since $P$ is independent and any five vertices of $Q\cup S$ contain
three in one of the cliques $Q,S$.
For $i=2,3$, the same degree argument excludes an induced $C_5$
meeting both $V_i$ and $U_i\cup Z_i$.
Neither set can contain such a cycle, since $V_i$ is independent
and $R[U_i\cup Z_i]$ is bipartite with parts $U_i,Z_i$.

For condition (ii), suppose that the red edges between a pair in
$Y_i$ and a pair in $Z_i$ form a perfect matching.
If $i=1$, both vertices of $Z_1$ must lie in $Q$, since a vertex
of $Y_1$ has no red neighbours in $P\cup S$.
Both pairs are therefore red.
If $i=2,3$, neither vertex of $Y_i$ can lie in $V_i$, since every
vertex of $V_i$ is adjacent to both vertices of $Z_i$.
Thus the two vertices of $Y_i$ lie in $U_i$, and both pairs are blue.
Lemma~\ref{lem:cycle} now shows that $R$ has no induced $C_5$.
Together with the earlier exclusion of copies using an added triple,
this proves that $G$ is $\K5$-free for every choice of the free pair colours.
\end{proof}

\subsection{The edge density}\label{subsec:density}

We now choose the class weights and the red probabilities of the
free pairs so that the gain in~\eqref{eq:goodman} exceeds the loss.
Let $\eps>0$ be a parameter, to be fixed sufficiently small at the end.
For $i\in[3]$ and $j\in\{2,3\}$, assign the following weights.
\[
\renewcommand{\arraystretch}{1.32}
\setlength{\arraycolsep}{6pt}
\begin{array}{c|c|cccc|ccc}
  U & X_i & Y_1 & P & Q & S & U_j & V_j & Z_j\\ \hline
  w(U) & 3\eps & \frac12-79\eps & 76\eps & 152\eps & \frac12-316\eps
       & 15\eps & 29\eps & 35\eps
\end{array}
\]
For sufficiently small $\eps$, the weights are positive and sum to one.
In the limit $\eps\to0$, only the red cliques $Y_1,S$ have positive
weights, both $1/2$, and all pairs between them are blue.
Thus we are perturbing the classical two-part construction.

Extend $w$ to unions of classes by additivity. In particular,
\[
  w(Z_1)=\tfrac12-88\eps,\qquad
  w(Y_2)=w(Y_3)=44\eps,\qquad
  w(Y_i)-w(Z_i)=w(X)=9\eps\quad(i\in[3]).
\]
The initial probabilities below balance $p(U)$ at $1/2$ in every
class except $Q$. We then correct the discrepancy at $Q$ by changing
only the red probability on $QS$.
Since $w(Q)=O(\eps)$ whereas $w(S)\to1/2$, a change of order $\eps$
in this probability changes $p(Q)$ by order $\eps$ but changes
$p(S)$ by only $O(\eps^2)$.

\begin{proof}[Proof of Theorem~\ref{thm:main} for $k=5$]
Assign the vertices of $V$ independently to the thirteen classes
according to $w$. Conditional on these assignments, colour each pair
in $Y_1Q$ or $QS$ red with probability $1/2$, and each pair in
$U_iZ_i$ red with probability $3/5$ for $i=2,3$, all independently.
All prescribed pair colours remain fixed.
Write $p_0(U)$ for the value of $p(U)$ with these initial probabilities.

For $i\in[3]$, the red neighbours of a vertex in $X_i$ lie in
$X$, $Y_i$ and the sets $Z_j$ with $j\ne i$. Hence
\[
 p_0(X_i)=w(X)+w(Y_i)+\sum_{\substack{j\in[3]\\j\ne i}}w(Z_j)
 =\tfrac12.
\]
For $\{i,j\}=\{2,3\}$, the red neighbourhood outside $W_i$ of a
vertex in $Y_i$ is $X_i\cup Z_1\cup Z_j$, of weight $1/2-50\eps$.
For a vertex in $Z_i$, it is $(X\setminus X_i)\cup Z_1\cup Y_j$,
of weight $1/2-38\eps$.
Adding the contributions from $W_i$ gives
\[
\begin{aligned}
 p_0(U_i)&=\tfrac12-50\eps+w(V_i)+\tfrac35w(Z_i)=\tfrac12,\\
 p_0(V_i)&=\tfrac12-50\eps+w(U_i)+w(Z_i)=\tfrac12,\\
 p_0(Z_i)&=\tfrac12-38\eps+w(V_i)+\tfrac35w(U_i)=\tfrac12.
\end{aligned}
\]
For the four classes in $W_1$, the colouring rules give
\[
\begin{aligned}
 p_0(Y_1)&=w(X_1)+w(Y_1)+\tfrac12w(Q)=\tfrac12,\\
 p_0(P)&=1-w(X_1)-w(Y_1)-w(P)=\tfrac12,\\
 p_0(S)&=1-w(X_1)-w(Y_1)-\tfrac12w(Q)=\tfrac12,\\
 p_0(Q)&=1-w(X_1)-\tfrac12\bigl(w(Y_1)+w(S)\bigr)
        =\tfrac12+\tfrac{389}{2}\eps.
\end{aligned}
\]
Here the last three formulas count the blue pairs and subtract
their probabilities from one.

Thus $p_0(U)=1/2$ for every $U\ne Q$.
To correct $p_0(Q)$, set
\[
  \eta=\frac{389\eps}{2w(S)}=\frac{389\eps}{1-632\eps}.
\]
For sufficiently small $\eps$, we have $0<\eta<1/2$.
Decrease the probability of red on $QS$ from $1/2$ to $1/2-\eta$.
This is a valid choice for the free pairs in $QS$, and the change
affects only $p(Q)$ and $p(S)$, giving
\[
  p(Q)=p_0(Q)-\eta w(S)=\tfrac12,
  \qquad
  p(S)=\tfrac12-\eta w(Q).
\]
Since $\eta=O(\eps)$ and $w(Q)=152\eps$, the remaining deviation
at $S$ is $O(\eps^2)$.
Applying~\eqref{eq:goodman} to the resulting random $3$-graph $G$,
we obtain, for every fixed triple $xyz$,
\begin{equation}\label{eq:delta}
  \Pr(xyz\in E(G))=\frac34+\delta,\qquad
  \delta=162\eps^3-3w(S)\bigl(\eta w(Q)\bigr)^2>0,
\end{equation}
where the inequality holds for all sufficiently small $\eps>0$,
because the second term is $O(\eps^4)$.
Fix such an $\eps$, so that $\delta>0$ is independent of $n$.
By linearity of expectation, $\mathbb E[e(G)]=(3/4+\delta)\binom n3$.
By Lemma~\ref{lem:construction}, every outcome is $\K5$-free, so
averaging gives
$\ex(n,\K5)\ge(3/4+\delta)\binom n3$ for every $n\ge5$.
Consequently, $\pi(\K5)\ge3/4+\delta>3/4$.
\end{proof}

\section{\texorpdfstring{The case $k=6$}{The case k = 6}}\label{sec:six}

We work with complements. For a $3$-graph $H$, its complement
$\overline H$ has vertex set $V(H)$ and edge set
$\binom{V(H)}3\setminus E(H)$.
Let $\alpha(H)$ denote the independence number of $H$, the largest size
of a vertex set spanning no edge.
Since $\overline H$ is $\K6$-free if and only if $\alpha(H)\le5$,
it suffices to construct $3$-graphs $H$ with $\alpha(H)\le5$ and
density less than $4/25$ by a fixed positive amount.

We start with a construction of Keevash and Mubayi
(see~\cite{Keevash2011}).
Fix $n\ge6$ and partition $n$ vertices into five parts $A,B,C,D,E$.
For two distinct parts $U,W$, an arrow $U\to W$ will represent all
triples with two vertices in $U$ and one in $W$.
Define $H_0$ by taking all triples within each part and all triples
represented by the directed cycle
\[
  A\longrightarrow B\longrightarrow C\longrightarrow D
   \longrightarrow E\longrightarrow A.
\]
An independent set in $H_0$ meets each part in at most two vertices.
If it contains two vertices of a part, it misses that part's
successor. Since distinct parts have distinct successors, the
number of parts it misses is at least the number it meets in two
vertices. Thus $\alpha(H_0)\le5$.
If each vertex chooses its part independently and uniformly, then
a fixed triple lies within one part with probability $5/5^3$ and
is represented by an arrow with probability $5\cdot3/5^3$.
The expected edge density of $H_0$ is therefore $4/25$.

Our construction makes two modifications to $H_0$.
Write $V=A\cup C$. The edges of $H_0$ contained in $V$ are precisely
$\binom A3\cup\binom C3$, so a fixed triple has conditional edge
probability $1/4$ given that all three vertices lie in $V$.
We construct $R$ and $G$ on $V$ as in Section~\ref{sec:five},
retaining the red--blue pair colouring, and replace these edges
by those of $\overline G$.
By~\eqref{eq:delta}, this reduces the conditional edge probability
to $1/4-\delta$, where $\delta>0$ is the constant fixed there.

The replacement may create independent triples within $A$ or $C$,
so the original bound of two vertices per part no longer applies.
We therefore also redirect the arrows for red pairs in $A$ and $C$,
interchanging their destinations $B,D$.
We choose the split $V=A\cup C$ so that an independent set containing
three vertices in either part, or two in each, must miss both $B$
and $D$. This controls independent sets meeting $B\cup D$.
For sets missing $B\cup D$, we use the $\K5$-freeness of $G$ and
the fact that every four vertices of $C$ contain a monochromatic
triple in $R$.
The redirection leaves the expected edge count unchanged, since a
third vertex is equally likely to lie in $B$ or $D$.
Thus the density improvement comes entirely from the replacement
inside $V$.

\subsection{The construction}\label{subsec:six-construction}

\begin{figure}[!ht]
\centering
\begin{tikzpicture}[x=.96pt,y=1pt,font=\small,
  region/.style={rounded corners=4pt,line width=.65pt,draw=ink!70,fill=ink!4},
  dest/.style={circle,draw=ink!85,inner sep=0pt,minimum size=20pt,fill=white},
  partarrow/.style={-{Stealth[length=4.6pt,width=3.8pt]},line width=1pt,draw=ink},
  bstep/.style={partarrow,draw=pairblue,dash pattern=on 3pt off 1.9pt},
  rstep/.style={partarrow,draw=pairred,line width=1.15pt},
  den/.style={text=ink,font=\small}]
  \foreach \n/\offset in {1/0,2/168,3/336}{
    \begin{scope}[shift={(\offset,0)}]
      \ifnum\n=1
        \draw[region] (0,57) rectangle (58,96);
        \draw[region] (68,57) rectangle (126,96);
        \node[den] at (29,85) {$\binom{A}{3}$};
        \node[den] at (97,85) {$\binom{C}{3}$};
      \else
        \draw[region,fill=ink!7] (0,57) rectangle (126,96);
        \node[den] at (63,85) {$\overline G$};
      \fi
      \node at (29,66) {$A$};
      \node at (97,66) {$C$};
      \node[dest] (b\n) at (29,10) {$B$};
      \node[dest] (d\n) at (97,10) {$D$};
    \end{scope}
  }
  \draw[partarrow] (29,57)--(b1);
  \draw[partarrow] (97,57)--(d1);
  \draw[bstep] (190,57)--(b2.120);
  \draw[rstep] (204,57)--(b2.60);
  \draw[rstep] (258,57)--(d2.120);
  \draw[bstep] (272,57)--(d2.60);
  \draw[bstep] (358,57)--(b3.120);
  \draw[bstep] (440,57)--(d3.60);
  \draw[rstep] (372,57)--(d3.120);
  \draw[rstep,preaction={draw=white,line width=4pt,-}] (426,57)--(b3.60);
  \foreach \s in {147,315}{
    \draw[partarrow,ink!50,line width=.85pt] (\s-11,76)--(\s+11,76);
  }
  \node at (63,-13) {Original triples};
  \node at (231,-13) {Replace triples on $A\cup C$};
  \node at (399,-13) {Redirect the red arrows};
\end{tikzpicture}
\caption{\small The two modifications of the five-part construction.
Dashed arrows apply to blue pairs and solid red arrows to red pairs.}
\label{fig:cycle}
\end{figure}
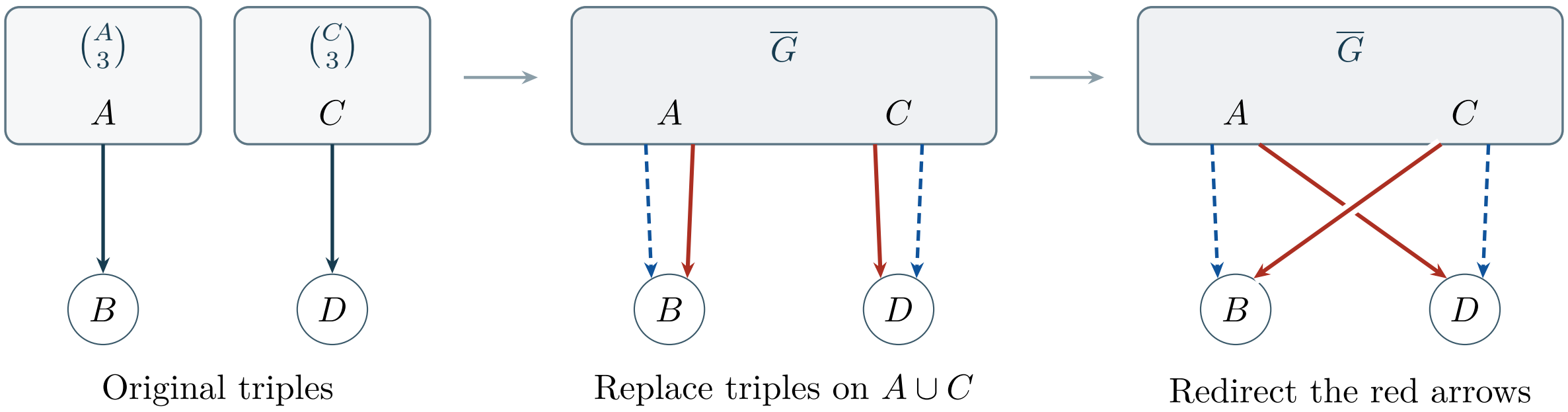

The construction is illustrated in Figure~\ref{fig:cycle}.
Let $V,B,D,E$ be pairwise disjoint finite sets, allowing empty parts.
On $V$, construct $R$ as in Subsection~\ref{subsec:colouring}, with
arbitrary class sizes and colours of the free pairs, and define $G$
by~\eqref{eq:G}. Put
\[
  C=X_1\cup Y_1\cup P,\qquad A=V\setminus C.
\]
Define a $3$-graph $H$ on $V\cup B\cup D\cup E$ as follows.
Take $H[V]=\overline G$.
For each pair contained in $A$ or $C$, include its union with every
vertex of the destination specified by its colour in $R$:
\[
\begin{array}{c|cc}
 \text{part containing the pair} & \text{blue pair} & \text{red pair}\\ \hline
 A & B & D\\
 C & D & B
\end{array}
\]
Also take all triples within each of $B,D,E$ and those represented
by $B\to C$, $D\to E$ and $E\to A$. These are all the edges of $H$.
Thus blue pairs retain their original destinations, while red pairs
exchange them.

\begin{lemma}\label{lem:six-construction}
For every choice of the class sizes and colours of the free pairs,
$\alpha(H)\le5$.
\end{lemma}

We first explain how the modified arrows control independent sets.
Every added triple in $X_1X_2X_3$ has two vertices in $A$ and one
in $C$. Hence an independent triple of $H$ contained entirely in
$A$ or entirely in $C$ belongs to $G$ but not to $X_1X_2X_3$.
It is therefore nonmonochromatic in $R$.
Its red and blue pairs have destinations $B$ and $D$, in some order,
so an independent set containing it must miss both parts.
For two vertices in each of $A,C$, the same conclusion follows
from the next lemma: pairs of the same colour in the two parts
have different destinations.

\begin{lemma}\label{lem:split}
If four vertices $a,a'\in A$ and $c,c'\in C$ form an independent
set in $H$, then $aa'$ and $cc'$ have the same colour in $R$.
\end{lemma}

\begin{proof}
The graph $R[C]$ consists of the clique $X_1\cup Y_1$ and the
isolated vertices in $P$.
Suppose first that $cc'$ is blue. One endpoint, say $c$, lies in
$P$, and is adjacent in $R$ to every vertex of $A$.
Since $H[V]=\overline G$, the triple $caa'$ belongs to $G$.
It is not an added triple because $c\notin X$, so it must be
nonmonochromatic. As $ca$ and $ca'$ are red, $aa'$ is blue.

Now suppose that $cc'$ is red but $aa'$ is blue.
Then $c,c'\in X_1\cup Y_1$.
All four triples on these vertices belong to $G$, and none is
an added triple.
Indeed, a triple containing $c,c'$ has two vertices in $C$,
whereas a triple containing $a,a'$ has a blue pair inside $A$;
the pair inside $A$ of an added triple lies in $X_2X_3$ and is red.
Thus all four triples are nonmonochromatic.

Since $cc'$ is red, each of $a,a'$ has at most one red neighbour
in $\{c,c'\}$. Since $aa'$ is blue, each of $c,c'$ has at least
one red neighbour in $\{a,a'\}$.
There are therefore exactly two red edges between the pairs,
and they form a perfect matching.
The vertices of $X_1$ have identical neighbourhoods in $A$,
so $c,c'$ cannot both lie in $X_1$.
At least one lies in $Y_1$, and its matched red neighbour lies in $Q$.
The other matched neighbour lies in $Q$ if its partner is in $Y_1$,
and in $X_2\cup X_3\cup Z_2\cup Z_3$ if its partner is in $X_1$.
Since $Q$ is a clique complete to these four classes, $aa'$ is red,
a contradiction.
\end{proof}

\begin{proof}[Proof of Lemma~\ref{lem:six-construction}]
Let $I$ be an independent set in $H$.
Each of $B,D,E$ contains at most two vertices of $I$, since all
triples within these parts are edges.

Suppose first that $I$ meets $B\cup D$.
By the observation preceding Lemma~\ref{lem:split},
$|I\cap A|,|I\cap C|\le2$.
If both intersections have size two, the lemma says that the
two pairs have the same colour. Their destinations are then
$B$ and $D$, forcing $I$ to miss both parts, a contradiction.
Thus at most one of $A,C$ contains two vertices of $I$.

A pair of vertices of $I$ in $B,D,E$ forces $I$ to miss $C,E,A$,
respectively. The possible pair in $A$ or $C$ forces $I$ to miss
either $B$ or $D$.
All these excluded parts are distinct.
Thus the number of parts missed by $I$ is at least the number
containing two of its vertices. As every part contains at most
two vertices of $I$, we obtain $|I|\le5$.

Suppose next that $I$ misses $B\cup D$.
Since $H[V]=\overline G$ and $G$ is $\K5$-free, $|I\cap V|\le4$.
If $|I\cap E|\le1$, then $|I|\le5$.
Otherwise $I$ contains two vertices of $E$, and the arrow $E\to A$
forces $I\cap A=\varnothing$.
Hence $I\subseteq C\cup E$.
Any four vertices of $C$ contain a monochromatic triple in $R$:
either three lie in the red clique $X_1\cup Y_1$, or at least two
lie in $P$ and form a blue triple with any third vertex.
No triple wholly in $C$ belongs to $X_1X_2X_3$, so this
monochromatic triple is an edge of $H$.
Therefore $|I\cap C|\le3$, and again $|I|\le5$.
\end{proof}

\subsection{The edge density}\label{subsec:six-density}

We use the fixed parameter $\eps$, weights $w$, and final red
probabilities from Subsection~\ref{subsec:density}, with $\delta>0$
as in~\eqref{eq:delta}.

\begin{proof}[Proof of Theorem~\ref{thm:main} for $k=6$]
Assign each of $n\ge6$ vertices independently to $V,B,D,E$ with
probabilities $2/5,1/5,1/5,1/5$, respectively.
Conditional on these assignments, assign each vertex of $V$
independently to one of the thirteen classes according to $w$.
Conditional on all class assignments, colour the free pairs
independently with the prescribed probabilities.
Construct $H$ as in Subsection~\ref{subsec:six-construction}.
By Lemma~\ref{lem:six-construction}, every outcome of $\overline H$
is $\K6$-free.

The weights $w$ are conditional class weights within $V$, and
\[
  w(C)=3\eps+(1/2-79\eps)+76\eps=1/2.
\]
Consequently, the induced assignments to $A,B,C,D,E$ are independent
and uniform, so the five-part construction $H_0$ on these parts has
expected density $4/25$.
Conditional on the location and colour of a red pair inside $A$
or $C$, a third vertex is independently equally likely to lie
in $B$ or $D$.
Interchanging the pair's destination therefore leaves the expected
number of these triples unchanged.
For a fixed triple, the probability that all three vertices lie in
$V$ is $(2/5)^3$. Conditional on this event, replacing the edges
of $H_0$ by those of $\overline G$ decreases its edge probability
from $1/4$ to $1/4-\delta$.
All remaining edge rules agree with those of $H_0$. Thus
\[
  \mathbb E[e(H)]=
  \left(\frac4{25}-\left(\frac25\right)^3\delta\right)\binom n3.
\]

By averaging, for each $n\ge6$ some outcome of $\overline H$ has at least
$\bigl(21/25+(2/5)^3\delta\bigr)\binom n3$ edges.
Consequently,
\[
  \pi(\K6)\ge\frac{21}{25}+\left(\frac25\right)^3\delta
  >\frac{21}{25}.\qedhere
\]
\end{proof}

\section{\texorpdfstring{The case $k\ge7$}{The case k \unichar{8805} 7}}\label{sec:more}

\begin{proof}[Proof of Theorem~\ref{thm:main} for $k\ge7$]
Write $k-1=2a+3b$ with $b\in\{0,1\}$. Since $k\ge7$, we have
$a\ge2$. In the construction from the introduction, let $U$ be the
union of two of the independent parts. The edges in $U$ are precisely
the triples meeting both parts, so the density on $U$ is $3/4+o(1)$. Replace the $3$-graph on $U$
by a $\K5$-free $3$-graph of density at least $3/4+\delta$ from
Section~\ref{sec:five}, keeping all other triples unchanged.

A clique now has at most four vertices in $U$, at most two in each
of the $a-2$ remaining independent parts and at most three in the
remaining part if $b=1$. Thus its order is at most $4+2(a-2)+3b=k-1$.
The number of edges increases by at least
$(\delta-o(1))\binom{|U|}{3}$. Since $|U|/n\to4/(k-1)$, we obtain
\[
  \pi(\K{k})\ge 1-\frac4{(k-1)^2}
    +\left(\frac4{k-1}\right)^3\delta
  >1-\frac4{(k-1)^2}.
\]
This completes the proof of Theorem~\ref{thm:main}. 
\end{proof}

\paragraph{Declaration of AI use.}
The proof was obtained by GPT-6.3 Astra. The authors directed the process and independently verified the proof. ChatGPT was also used to assist with proofreading. The authors take full responsibility for the content and correctness of this manuscript.

\end{document}